\documentclass[a4paper,11pt]{amsart}

\usepackage{amsmath,amssymb,amsthm,latexsym,amscd,mathrsfs}
\usepackage{indentfirst}
\usepackage{stmaryrd}
\usepackage{graphicx}
\usepackage{extarrows}
\usepackage{multirow}
\usepackage{amsfonts}
\usepackage{color}
\usepackage{pictexwd,dcpic}
\usepackage{psfrag}
\usepackage{hyperref}
\usepackage{comment}
\usepackage{enumerate}
\numberwithin{equation}{section} \theoremstyle{plain}
\newtheorem{thm}{Theorem}[section]

\newtheorem{prop}[thm]{Proposition}
\newtheorem{lem}[thm]{Lemma}
\newtheorem{cor}[thm]{Corollary}
\newtheorem{defn}[thm]{Definition}

\newtheorem{exmp}[thm]{Example}


\newcommand{\R}{\mathbb{R}}
\newcommand{\C}{\mathbb{C}}

\DeclareMathOperator{\rank}{rank}

\DeclareMathOperator{\Hess}{Hess}
\DeclareMathOperator{\im}{im}

\makeatletter
\@ifundefined{subjclassname@2020}{%
  \@namedef{subjclassname@2020}{\textup{2020} Mathematics Subject Classification}}{}
\makeatother
\hypersetup{pdftitle={A Bernstein theorem for entire austere graphs with flat normal connection},pdfauthor={Jianquan Ge and Keyan Luo}}
\title[A Bernstein theorem for entire austere graphs]{A Bernstein theorem for entire austere graphs with flat normal connection}
\author[J. Q. Ge]{Jianquan Ge}
\address{School of Mathematical Sciences, Beijing Normal University, Beijing 100875, P. R. China}
\email{jqge@bnu.edu.cn}
\author[K. Y. Luo]{Keyan Luo$^{*}$}
\address{School of Mathematical Sciences, Beijing Normal University, Beijing 100875, P. R. China}
\email{kyluo@mail.bnu.edu.cn}
\thanks{$^{*}$ Corresponding author.}
\thanks{J. Q. Ge is partially supported by the NSFC (No. 12571049) and the Fundamental Research Funds for the Central Universities.}
\date{}
\begin{document}
\begin{abstract}
We prove that an entire austere graph of $F\colon \mathbb{R}^{n}\rightarrow\mathbb{R}^{m}$ in $\mathbb{R}^{n+m}$
with flat normal connection is an affine $n$-plane, for all $n,m\ge1$.
This generalizes the theorem of Ge--Jia--Zhou to
arbitrary codimension under the assumption of a flat normal connection. Moreover, the assumption is necessary, since the holomorphic graph
$\{(z,z^2):z\in\mathbb{C}\}\subset\mathbb{C}^2$ is a non-flat entire
austere graph.
\end{abstract}
\maketitle

\section{Introduction}\label{sec introduction}

The classical Bernstein problem asks whether an entire minimal graph $M^n$ in Euclidean space $\mathbb{R}^{n+1}$ is an affine hyperplane. Bernstein proved this for $n=2$ in \cite{Bernstein}. The conclusion was then extended to $n\leq 7$ by the work of Fleming, De Giorgi, Almgren, and Simons \cite{Fleming,DeGiorgi,Almgren,Simons}. However, the theorem does not hold for $n\geq 8$ since Bombieri, De Giorgi, and Giusti \cite{BombieriDeGiorgiGiusti} constructed non-flat entire minimal graphs in $\mathbb{R}^9$, which also give examples in higher dimensions.

A natural refinement of the problem arises from the notion of
austerity introduced by Harvey and Lawson in \cite{HarveyLawson}.
An immersion is said to be austere if, for every normal direction, the nonzero principal curvatures are symmetric about zero. In particular, austerity is equivalent
to minimality for surfaces. In \cite[Theorem~1.1]{GeJiaZhou}, Ge, Jia, and Zhou proved that every entire austere graph $M^n$ in the Euclidean space $\R^{n+1}$ is an affine hyperplane for
every $n\geq 1$. 

However, in higher codimension, there exist austere entire graphs which are non-flat. For example, the holomorphic curve
$\{(z,z^2):z\in\C\}$ in $\C^2$ is such an entire austere surface with nonzero
normal curvature at the origin. Tsai, Tsui, Wan, and Wang \cite{TsaiTsuiWanWang}
constructed further examples of non-flat entire austere graphs by
evolving affine planes. These examples further
raise the question of which geometric hypothesis can restore
rigidity.

In arbitrary codimension, M.-T. Wang \cite[Theorem~A]{Wang}
proved rigidity for entire minimal graphs under
a uniform area-decreasing condition and a bounded-slope hypothesis. Ding, Jost, and Xin \cite[Theorem~1.3]{DingJostXin} proved that, for some $\Lambda>1$, every entire minimal graph over $\R^n$ ($n\le7$) with $2$-dilation at most $\Lambda$ is an affine plane.

Flatness of the normal connection is automatic for hypersurfaces. For entire minimal graphs
with flat normal connection, Smoczyk, Wang, and Xin \cite{SWX} obtained rigidity under a volume growth condition that was removed in dimension two.

In this article, we prove that entire austere graphs with flat normal connection are affine spaces, which generalizes the hypersurface theorem of Ge--Jia--Zhou \cite[Theorem~1.1]{GeJiaZhou}, and the minimal entire graph Theorem of Smoczyk--Wang--Xin \cite[Theorem~4]{SWX} to austere graphs of arbitrary dimension. Here, the assumption that the graph is entire is necessary, since there are infinitely many non-flat austere submanifolds with flat normal connection (see Ge--Zhou \cite{GeZhou}).
\begin{thm}\label{thm main theorem}
Let $M^n$ be an austere entire graph in the Euclidean space $\mathbb{R}^{n+m}$ with flat normal connection. Then $M$ is an affine plane.
\end{thm}
In complex coordinates, the real affine conclusion of 
Theorem~\ref{thm main theorem} gives the following corollary.
\begin{cor}\label{cor main theorem}
Let $F\colon \C^k\to\C^\ell$ be a smooth map such that the graph of $F$ is austere in $\C^{k+\ell}$ with flat normal connection. Then the map $F$ is real affine and has the form
\begin{equation}\label{eq cor main theorem}
    F(z)=Az+B\overline z+c,
\end{equation}
for some matrices $A,B\in\C^{\ell\times k}$ and $c\in\C^\ell$. In particular, if $F$ is holomorphic, then $B=0$ and $F$ is complex affine.
\end{cor}

The paper is organized as follows. In Section~\ref{sec preliminaries}, we introduce the notation and some results on austere submanifolds. Then, in Section~\ref{sec orthogonality of the principal normals}, we study complete austere submanifolds in Euclidean spaces with flat normal connection and prove the orthogonality of linearly independent principal normals. In Section~\ref{sec decomposition theorem for austere entire graph with flat normal connection}, we prove a decomposition theorem for entire austere graphs in Euclidean spaces with flat normal connection. This theorem states that if the original graph $M^n$ is non-flat, then it admits a non-flat austere entire hypersurface graph as a factor. Finally, in Section~\ref{sec proof of the main theorem}, we obtain the generalized Bernstein theorem in our article.

\section{Preliminaries}\label{sec preliminaries}
In this section, we will introduce some notation and lemmas used in the proof.

Let $f\colon M^n\rightarrow \mathbb{R}^{n+m}$ be an isometric immersion with flat normal connection, where $D$ and $\nabla$ are the Levi-Civita connections on $\mathbb{R}^{n+m}$ and $M$, respectively. Denote the normal connection by $\nabla^\bot$, the second fundamental form by $B$, and the shape operator by $A$. Then, for all $X,Y,Z,W\in\chi(M)$ and $\xi\in \Gamma(NM)$,
\begin{align*}
    D_XY=\nabla_XY+B(X,Y),\qquad D_X\xi=-A_\xi X+\nabla_X^\bot\xi.
\end{align*}
The curvature tensor $R$ of $M$ is defined as
\begin{align*}
    R(X,Y)Z=\nabla_X\nabla_YZ-\nabla_Y\nabla_XZ-\nabla_{[X,Y]}Z.
\end{align*}
Let $R(X,Y,Z,W)=\langle R(X,Y)W,Z \rangle$. Then the Gauss equation becomes
\begin{align*}
    R(X,Y,Z,W)=\langle B(X,Z),B(Y,W) \rangle-\langle B(X,W),B(Y,Z) \rangle.
\end{align*}

Since the normal connection is flat, the tangent space at each point $p$ of $M$ admits the following orthogonal decomposition (cf.~\cite{DajczerTojeiro})
\begin{align*}
    T_pM=\mathcal{E}_1\oplus\cdots\oplus\mathcal{E}_{s(p)}\oplus\mathcal{N}_p,
\end{align*}
such that for $1\leq i\leq s(p)$, the subspace
\begin{align*}
    \mathcal{E}_i(p)=\{X\in T_pM\mid B(X,Y)=\langle X,Y \rangle\eta_i,\ \forall\,Y\in T_pM\}
\end{align*}
is nontrivial. Here, the nonzero vectors $\eta_i(p)$ are called the principal normals at $p$, and $s(p)$ is the number of distinct nonzero principal normals, with $0\leq s(p)\leq n-\dim\mathcal{N}_p$. The subspace $\mathcal{N}_p=\{X\in T_pM\mid B(X,Y)=0,\ \forall\,Y\in T_pM\}$ is the relative nullity at $p$, which can also be seen as the eigenspace of the zero principal normal.

The first normal space of $M$ at $p$ is defined by
\begin{align*}
    N_1(p)
    &=\operatorname{span}\{B_p(X,Y)\mid X,Y\in T_pM\}=\operatorname{span}\{\eta_1(p),\ldots,\eta_{s(p)}(p)\}.
\end{align*}
If $\dim N_1(p)$ is constant on an open subset $\Omega$,
then $N_1$ forms a smooth subbundle of the
normal bundle over $\Omega$ called the first normal bundle of $M$.

If the nonzero principal normals $\eta_{i}$ and $\eta_j$ are linearly dependent at $p$, we can consider the direct sum $\mathcal{E}_i(p)\oplus\mathcal{E}_j(p)$. An analogous procedure gives the following decomposition
\begin{align}\label{eq TM decomposition}
    T_pM=E_1\oplus E_2\oplus \cdots\oplus E_r\oplus \mathcal{N}_p,
\end{align}
which states that there are $r$ pairwise linearly independent principal normals at $p$. We also denote by $E=\mathcal{N}^{\bot}$ the orthogonal
complement of the relative nullity in $TM$. Moreover, for any principal normal $\eta$ associated with $E_i(p)$, we have
\begin{align}\label{eq:unitprincipalnormal}
    \eta\in \mathbb{R}\nu_i,
\end{align}
where $\nu_i(p)=\eta_{i}/|\eta_{i}|$ is the unitization of a corresponding nonzero principal normal $\eta_{i}$.

Set $r^*(p)=n-\dim\mathcal{N}_p$ and $r_*=\max_M r^*(p)$. We will call $r_*$ the maximal common rank of $M$. Note that if $r_*=0$, then $M$ is totally geodesic in $\mathbb{R}^{n+m}$ and Theorem~\ref{thm main theorem} follows immediately. Henceforth, we will assume that $r_*>0$, which also means that the original graph $M$ is non-flat.

Define the set $U=\{p\in M\mid r^*(p)=r_*\}\subset M$, called the maximal common rank set. Then $U$ is nonempty and, by \cite{DajczerTojeiro}, open in $M$. If $n-r_*>0$, then $\mathcal{N}$ forms a smooth distribution of rank $n-r_*$ on $U$. Moreover, the distribution is integrable, and its leaves are totally geodesic submanifolds of $M$. If $M$ is complete, the maximal leaves are complete on $U$.

\begin{defn}[regular domain $\Omega$]
   A nonempty connected open set $\Omega\subset U$ is called a regular domain if the number $s(p)$ of distinct nonzero principal normals and their multiplicities $\dim\mathcal{E}_i$ are constant on $\Omega$.
\end{defn}
By \cite{DajczerTojeiro}, since we assume that $r_*>0$, the maximal common rank set $U$ contains such a regular domain $\Omega$. Moreover, $\mathcal{E}_1,\ldots,\mathcal{E}_s$ form smooth principal distributions and the principal normals $\eta_i$ are smooth normal vector fields on $\Omega$.  

We then further specialize to complete austere isometric immersions in Euclidean spaces with flat normal connection. The following lemma in \cite{IkawaSakaiTasaki} states that the principal normals for such an immersion are also symmetric about zeros.
\begin{lem}\label{lem pair principal normal}\cite{IkawaSakaiTasaki}
    Let $f\colon M^n\rightarrow \mathbb{R}^{n+m}$ be an austere isometric immersion with flat normal connection. For any $p\in M$, if $\eta$ is a principal normal at $p$, then so is $-\eta$.
\end{lem}

Finally, if $M$ is an entire austere graph, its graph parametrization is real analytic by
\cite[Theorem~6.8.1]{MorreyBook}.

\section{Orthogonality of the principal normals}\label{sec orthogonality of the principal normals}
In this section, we study complete austere immersions $f\colon M^n\to\R^{n+m}$ with flat normal connection. 

We prove that on a regular domain $\Omega$, linearly independent principal normals are pairwise orthogonal. Therefore, the unitizations $\{\nu_i=\eta_i/|\eta_i|\}_{i=1}^r$ in \eqref{eq:unitprincipalnormal} with $\eta_i$ the principal normals corresponding to $E_i$ of \eqref{eq TM decomposition}, form an orthonormal basis of the first normal space $N_1$ on $\Omega$. In particular, $\dim N_1=r$ is constant on $\Omega$. 

\begin{thm}\label{thm orthogonal principal normals}
Let $f\colon M^n\rightarrow\mathbb{R}^{n+m}$ be a complete austere immersion with flat normal connection. Then on a regular domain $\Omega\subset U$ in the maximal common rank set, any linearly independent principal normals $\eta$ and $\xi$ are orthogonal.
\end{thm}

On a regular domain $\Omega$, since the multiplicities are constant, we can choose a principal frame $\{e_i\}_{i=1}^n$ such that the second fundamental form $B$ is diagonalized as
\begin{align*}
    B(e_i,e_j)=\delta_{ij}\eta_i,
\end{align*}
where $\eta_i$ is a principal normal. Let 
\begin{align*}
    \Gamma_{ij}^k=\langle \nabla_{e_i}e_j,e_k \rangle,\qquad p_i=(\nabla_{e_i}e_i)_{\mathcal{N}},
\end{align*}
where $(\nabla_{e_i}e_i)_{\mathcal{N}}$ is the $\mathcal{N}$-component of the vector. Since $M$ is a submanifold of Euclidean space, the Codazzi equations reduce to 
\begin{align*}
    \nabla_{X}B(Y,Z)=\nabla_{Y} B(X,Z),
\end{align*}
for all $X,Y,Z\in \chi(M)$, where 
\begin{align*}
    \nabla_{X} B(Y,Z)=\nabla_X^\bot B(Y,Z)-B(\nabla_XY,Z)-B(\nabla_XZ,Y).
\end{align*}
In the principal frame $\{e_i\}_{i=1}^n$, the Codazzi equations become
\begin{align}
    \nabla_{e_i}^\bot\eta_j&=\Gamma_{jj}^i(\eta_j-\eta_i),\label{eq codazzi 1}\\
    \Gamma_{ij}^k(\eta_j-\eta_k)&=\Gamma_{ji}^k(\eta_i-\eta_k),\label{eq codazzi 2}
\end{align}
for pairwise distinct $i,j,k$.

We now prove the parallelism of the unitized principal normals.
\begin{lem}\label{lem parallel unitized principal normals}
On a regular domain $\Omega$, 
\begin{enumerate}
    \item\label{item lem 3.2 parallel unit principal normal} The unitization $\nu$ of any nonzero principal normal is parallel with respect to the normal connection, i.e., for all $X\in \chi(\Omega)$,
          $\nabla_X^\bot \nu=0$. Moreover, each $E_i$ defined by \eqref{eq TM decomposition} forms a smooth distribution on $\Omega$.
           \item\label{item 2 lem 3.2} If the principal normals $\eta_i$ and $\eta_j$ are linearly independent, then we have
    \begin{align*}
        \nabla_Z^\bot\eta_i=0,\quad\text{i.e.,}\quad Z(|\eta_i|)=0, \qquad \text{for all } Z\in\Gamma(E_j).
    \end{align*}
       \item\label{item 3 lem 3.2} If the principal vectors $e_i$ and $e_j$ satisfy $\eta_i=-\eta_j\neq 0$, where $\eta_i=B(e_i,e_i)$, then $p_i=p_j$.
\end{enumerate}
\end{lem}

\begin{proof}
To prove \eqref{item lem 3.2 parallel unit principal normal}, it suffices to prove that for every nonzero principal normal $\eta_i$,
    \begin{align}\label{eq lem 3.2 item 1}
        \nabla_X^\bot\eta_i\in \mathbb{R}\eta_i,\qquad\forall\,X\in \chi(\Omega).
    \end{align}
Indeed, for the unitization $\nu_i=\eta_i/|\eta_i|$, we have $\nabla_X^\bot\nu_i\in\eta_i^\bot$ and
\begin{align*}
    \nabla_X^\bot\nu_i
    &=X\!\left(\frac{1}{|\eta_i|}\right)\eta_i
      +\frac{1}{|\eta_i|}\nabla_X^\bot\eta_i
      \in\mathbb{R}\eta_i.
\end{align*}
Thus $\nabla_X^\bot\nu_i=0$.

To prove \eqref{eq lem 3.2 item 1}, we set $X=e_k$ being a principal vector and consider the following three cases. If the principal normal $\eta_k\in\mathbb{R}\eta_i$ and $\eta_k\notin\{\pm \eta_i\}$, then by the Codazzi equation~\eqref{eq codazzi 1}, we have
\begin{align*}
    \nabla_{e_k}^\bot\eta_i\in\mathbb{R}(\eta_i-\eta_k)=\mathbb{R}\eta_i.
\end{align*}
Next, suppose that $\eta_k=\eta_i$ (the case $\eta_k=-\eta_i$ is similar). By Lemma~\ref{lem pair principal normal}, there exists a principal normal $\eta_j$ such that $\eta_j=-\eta_i$ and $\eta_k\neq \eta_j$. Thus, using the Codazzi equation~\eqref{eq codazzi 1} again gives $\nabla_{e_k}^\bot\eta_i=-\nabla_{e_k}^\bot\eta_j\in\mathbb{R}\eta_i$. Finally, if $\eta_k$ and $\eta_i$ are linearly independent, we prove that 
\begin{align*}
    \nabla_{e_k}^\bot\eta_i=0.
\end{align*}
Indeed, for $\eta_i$ and $\eta_j=-\eta_i$, \eqref{eq codazzi 1} gives
\begin{align*}
    \nabla_{e_k}^\bot\eta_i&=\Gamma_{ii}^k(\eta_i-\eta_k),\\
    \nabla_{e_k}^\bot\eta_j&=\Gamma_{jj}^k(\eta_j-\eta_k).
\end{align*}
Combining the above equations gives
\begin{align*}
   (\Gamma_{ii}^k-\Gamma_{jj}^k)\eta_i=(\Gamma_{ii}^k+\Gamma_{jj}^k)\eta_k.
\end{align*}
Since $\eta_i$ and $\eta_k$ are linearly independent, it follows that
\begin{align}\label{eq lem 3.2 christoffel}
    \Gamma_{ii}^k=\Gamma_{jj}^k=0,
\end{align}
and
\begin{align}\label{eq lem 3.2 parallel independent}
 \nabla_{e_k}^\bot\eta_i=0.
\end{align}
Thus, the preceding arguments show that the unitized principal normals are parallel and thus have constant angles between each other on $\Omega$. By definition, each $E_i$ of \eqref{eq TM decomposition} consists of some fixed smooth principal distributions and thus is a smooth distribution itself.   The conclusion \eqref{item lem 3.2 parallel unit principal normal} is proved. 

The second conclusion \eqref{item 2 lem 3.2} follows immediately from equation~\eqref{eq lem 3.2 parallel independent}.

Finally, to prove \eqref{item 3 lem 3.2}, assume that the principal vectors $e_i,e_j$ satisfy $\eta_i=-\eta_j\neq 0$. Then, for any $T\in \Gamma(\mathcal{N})$, by the Codazzi equation~\eqref{eq codazzi 1},
    \begin{align*}
        \nabla_T^\bot\eta_i&=\langle \nabla_{e_i}e_i,T \rangle(\eta_i-0)=\langle \nabla_{e_i}e_i,T \rangle\eta_i,\\
        \nabla_T^\bot\eta_j&=\langle \nabla_{e_j}e_j,T \rangle\eta_j.
    \end{align*}
Combining the equations above, we obtain
\begin{align*}
    \bigl(\langle \nabla_{e_i}e_i,T \rangle-\langle \nabla_{e_j}e_j,T \rangle\bigr)\eta_i=0.
\end{align*}
Since $T$ is arbitrary, it follows that
\begin{align*}
    (\nabla_{e_i}e_i)_{\mathcal{N}}=(\nabla_{e_j}e_j)_{\mathcal{N}},\qquad\text{i.e.,}\qquad p_i=p_j.
\end{align*}
The lemma is proved.
\end{proof}

\begin{lem}\label{lem 3.3 calculation inner product}
Suppose that the principal normals $\eta_i$ and $\eta_j$ are linearly independent. Then
\begin{align}\label{eq lem 3.3 calculation}
    \langle \eta_i,\eta_j \rangle=-\langle p_i,p_j \rangle+2\sum_{k}\Gamma_{ij}^k\Gamma_{ji}^k.
\end{align}

In particular, if $\bigl(\Gamma_{ij}^k\Gamma_{ji}^k\bigr)(p)\neq 0$ for some $k$ and $p\in \Omega$, then
\begin{align}\label{eq lem 3.3 conclusion eta k}
    \eta_k=(1-t)\eta_i+t\eta_j,
\end{align}
where $t\in \mathbb{R}$ and $t\notin \{0,1\}$.
\end{lem}
\begin{proof}
 Let $\{e_i\}_{i=1}^n$ be a principal frame. By the Gauss equation, 
\begin{align}\label{eq lem 3.3 gauss}
        K(e_i,e_j)=\langle \eta_i,\eta_j \rangle-|B(e_i,e_j)|^2=\langle \eta_i,\eta_j \rangle,
    \end{align}
where the sectional curvature is given by $K(e_i,e_j)=\langle R(e_i,e_j)e_j,e_i \rangle$.

Since $\eta_i$ and $\eta_j$ are linearly independent, \eqref{eq lem 3.2 christoffel} gives $\Gamma_{ii}^j=\Gamma_{jj}^i=0$. Then, for any principal normal $\eta_k\neq 0$, $\Gamma_{ii}^k\Gamma_{jj}^k=0$, which implies that
\begin{align}\label{eq lem 3.3 item 1}
    \langle \nabla_{e_i}e_i,\nabla_{e_j}e_j \rangle=\langle p_i,p_j\rangle.
\end{align}
Then, since $\langle \nabla_{e_i}e_j,e_i \rangle=\langle \nabla_{e_j}e_j,e_i \rangle=0$, differentiation gives
\begin{align*}
   \langle \nabla_{e_i}e_j,\nabla_{e_j}e_i \rangle&=- \langle \nabla_{e_j}\nabla_{e_i}e_j,e_i \rangle,\\
   \langle \nabla_{e_i}e_i,\nabla_{e_j}e_j \rangle&=- \langle \nabla_{e_i}\nabla_{e_j}e_j,e_i \rangle.
\end{align*}
Thus, by the Gauss equation~\eqref{eq lem 3.3 gauss} and \eqref{eq lem 3.3 item 1}, it follows that
\begin{align*}
    \langle \eta_i,\eta_j \rangle&=-\langle \nabla_{e_i}e_i,\nabla_{e_j}e_j \rangle+\langle\nabla_{e_i}e_j,\nabla_{e_j}e_i \rangle-\langle \nabla_{[e_i,e_j]}e_j,e_i \rangle\\
    &=-\langle p_i,p_j \rangle+\sum_k\bigl(a_kb_k+(b_k-a_k)c_k\bigr),
\end{align*}
where $a_k,b_k,c_k$ are defined by 
\begin{align*}
    a_k=\Gamma_{ij}^k,\qquad b_k=\Gamma_{ji}^k,\qquad c_k=\Gamma_{kj}^i.
\end{align*}
Then, to prove \eqref{eq lem 3.3 calculation}, we only need to prove that $(b_k-a_k)c_k=a_kb_k$. 

Indeed, for $k\notin \{i,j\}$, using the Codazzi equation~\eqref{eq codazzi 2} and $\Gamma_{jk}^i=-b_k$ gives
\begin{align}
    a_k(\eta_j-\eta_i)&=(b_k-a_k)(\eta_i-\eta_k),\label{eq lem 3.3 item 2.1}\\
    c_k(\eta_j-\eta_i)&=b_k(\eta_i-\eta_k).\label{eq lem 3.3 item 2.2}
\end{align}
Combining the above equations gives
\begin{align}\label{eq lem 3.3 item 3}
    (b_k-a_k)c_k=a_kb_k
\end{align}
since $\eta_i$ and $\eta_j$ are linearly independent.
For $k\in\{i,j\}$, equation~\eqref{eq lem 3.3 item 3} also holds since $a_k=b_k=c_k=0$. It follows that
\begin{align*}
    \langle \eta_i,\eta_j \rangle+\langle p_i,p_j \rangle&=\sum_k\bigl(a_kb_k+(b_k-a_k)c_k\bigr)\\
    &=2\sum_k\Gamma_{ij}^k\Gamma_{ji}^k,
\end{align*}
which proves \eqref{eq lem 3.3 calculation}. 

Furthermore, if there exist $k\in\{1,\ldots,n\}$ and $p\in \Omega$ such that $\bigl(\Gamma_{ij}^k\Gamma_{ji}^k\bigr)(p)\neq 0$, then by equation~\eqref{eq lem 3.3 item 2.1}, we have
\begin{align*}
    \eta_k=(1-t)\eta_i+t\eta_j,\qquad t=\frac{a_k}{a_k-b_k}\notin\{0,1\},
\end{align*}
and the lemma is proved.
\end{proof}

\begin{lem}\label{lem 3.4 non-orthogonal parallel}
Let $\eta_i$ and $\eta_j$ be two linearly independent principal normals such that $\langle\eta_i,\eta_j \rangle(p)\neq 0$. Then there exists a neighborhood $U_p$ of $p$ such that $\eta_i$ and $\eta_j$ are parallel with respect to the normal connection on $U_p$. 

In particular, if we set $\eta_i=\alpha\nu_i$ and $\eta_j=\beta\nu_j$, where $\nu_i$ and $\nu_j$ are the unitized principal normals, then we have $\nabla\alpha=\nabla\beta=0$ on $U_p$.
\end{lem}

\begin{proof}
First, we prove that $\nabla\alpha,\nabla\beta\in \Gamma(\mathcal{N})$. By Lemma~\ref{lem pair principal normal}, there exists a principal normal $\eta_l$ such that $\eta_l=-\eta_j$. Then, according to \eqref{eq lem 3.3 calculation}, we obtain
\begin{align*}
    \langle \eta_i,\eta_j \rangle&=-\langle p_i,p_j \rangle+2\sum_{k}\Gamma_{ij}^k\Gamma_{ji}^k,\\
    \langle \eta_i,\eta_l \rangle&=-\langle p_i,p_l \rangle+2\sum_{k}\Gamma_{il}^k\Gamma_{li}^k.
\end{align*}
Since $p_j=p_l$ by Lemma~\ref{lem parallel unitized principal normals}, the above equations give
\begin{align*}
    \langle \eta_i,\eta_j \rangle=\sum_{k=1}^n\left(\Gamma_{ij}^k\Gamma_{ji}^k-\Gamma_{il}^k\Gamma_{li}^k\right).
\end{align*}
Therefore, if $\langle \eta_i,\eta_j\rangle(p)\neq 0$, then there exist an index $k$ and a neighborhood $U_p$ of $p$ such that
\begin{align*}
    \Gamma_{ij}^k\Gamma_{ji}^k-\Gamma_{il}^k\Gamma_{li}^k\neq 0
\end{align*}
on $U_p$. Without loss of generality, we assume that $\Gamma_{ij}^k\Gamma_{ji}^k\neq 0$. If $\Gamma_{ij}^k\Gamma_{ji}^k=0$, we have $\Gamma_{il}^k\Gamma_{li}^k\neq 0$, and we shall consider the principal normals $\eta_i$ and $\eta_l$, in which case a similar argument proves parallelism.

By \eqref{eq lem 3.3 conclusion eta k}, since $\Gamma_{ij}^k\Gamma_{ji}^k\neq 0$ on $U_p$, we have
\begin{align}\label{eq lem 3.4 etak}
    \eta_k=(1-t)\eta_i+t\eta_j,
\end{align}
where $t$ is smooth on $U_p$ and $t\notin\{0,1\}$. Since $\eta_i$ and $\eta_j$ are linearly independent, \eqref{eq lem 3.4 etak} shows that $\eta_k$ is linearly independent of each of $\eta_i$ and $\eta_j$. Thus, by Lemma~\ref{lem parallel unitized principal normals}, differentiating equation~\eqref{eq lem 3.4 etak} along $Z\in \Gamma(E_i)$ gives
\begin{align*}
    0=(1-t)(Z\alpha)\nu_i+(Zt)(\eta_j-\eta_i),
\end{align*}
which implies that $Z\alpha=Zt=0$. Then, for $W\in \Gamma(E_s)$ such that $s\neq i$, Lemma~\ref{lem parallel unitized principal normals} also gives 
\begin{align*}
    \nabla_W^\bot\eta_i=(W\alpha)\nu_i=0,
\end{align*}
which implies that $W\alpha=0$. Therefore, we obtain that $Z\alpha=0$ for all $Z\in \Gamma(E)$, and $\nabla\alpha\in \Gamma(\mathcal{N})$.

We shall then prove that $\nabla\alpha=\nabla\beta=0$ on $U_p$. If $\mathcal{N}=0$, the conclusion is immediate. Otherwise, we set $T=\nabla\alpha\in \Gamma(\mathcal{N})$ and consider the splitting tensor on $E$ defined by
\begin{align*}
    C_T\colon E\longrightarrow E,\qquad X\longmapsto-(\nabla_XT)_E.
\end{align*}
The operator $C_T$ is self-adjoint since, for any $Z,W\in \Gamma(E)$,
\begin{align*}
    -\langle C_{\nabla\alpha}Z,W \rangle&=\langle (\nabla_Z\nabla\alpha )_E,W\rangle =\langle \nabla_Z\nabla\alpha,W \rangle\\
    &=\Hess\alpha(Z,W)=\Hess\alpha(W,Z)\\
    &=-\langle C_{\nabla\alpha}W,Z \rangle.
\end{align*}

We then claim that $C_T=0$ on $U_p$. In fact, for any $q\in U_p$, let $T_0=\nabla\alpha(q)\in\mathcal{N}_q$. If $T_0=0$, it follows that $C_{T_0}=0$ by linearity. Thus, it suffices to consider the case where $T_0\neq 0$. Set $\widetilde{T}=T_0/|T_0|$ and let $L_q$ be the maximal leaf of $\mathcal{N}$ through $q$. Then $L_q$ is complete since $M$ is complete. Let $\gamma\subset L_q$ be a unit-speed geodesic contained in $L_q$ such that $\gamma(0)=q$, $\gamma'(0)=\widetilde{T}$, and $\gamma'(t)\in \mathcal{N}_{\gamma(t)}$ since $L_q$ is totally geodesic. By \cite[Proposition~13.8]{DajczerTojeiro}, the only possible real eigenvalue
of the tensor $C_{\widetilde{T}}$ is zero. Since $C_{\widetilde{T}}$ is self-adjoint, we have $C_{\widetilde{T}}=0$ and $C_{T_0}=0$. The claim is proved.

Finally, it remains to prove that $\nabla\alpha=0$ on $U_p$. By the Codazzi equation~\eqref{eq codazzi 1}, for any $T\in\Gamma(\mathcal{N})$ and $\eta_i=B(e_i,e_i)$, we have
\begin{align*}
    \nabla_T^\bot\eta_i=-B(\nabla_{e_i}T,e_i)-B(\nabla_{e_i}e_i,T).
\end{align*}
Since $T\in\Gamma(\mathcal{N})$, $A_{e_\alpha} T=0$, where $e_\alpha$ is a normal frame vector. It follows that 
\begin{align*}
    B(\nabla_{e_i}e_i,T)=\sum_\alpha\langle A_{e_\alpha}T,\nabla_{e_i}e_i \rangle e_\alpha=0.
\end{align*}
Thus, 
\begin{align*}
    \nabla_T^\bot\eta_i=-B(\nabla_{e_i}T,e_i)=-\langle \nabla_{e_i}T,e_i \rangle\eta_i=\langle C_T{e_i},e_i \rangle\eta_i.
\end{align*}
Since $\eta_i=\alpha \nu_i$,
\begin{align*}
    \nabla_T^\bot\eta_i=(T\alpha)\cdot \nu_i+\alpha\nabla_T^\bot\nu_i.
\end{align*}
Since $\langle\nabla_T^\bot\nu_i,\nu_i\rangle=0$, it follows that for all $T\in\Gamma(\mathcal{N})$,
\begin{align*}
    T\alpha=\langle C_T{e_i},e_i \rangle\alpha.
\end{align*}
Taking $T=\nabla\alpha$ gives
\begin{align*}
    \nabla\alpha(\alpha)=\langle \nabla\alpha,\nabla\alpha \rangle=\langle C_{\nabla\alpha}{e_i},e_i \rangle\alpha=0.
\end{align*}
Thus $\nabla\alpha=0$ on $U_p$. The lemma is proved.
\end{proof}

Finally, we prove the orthogonality theorem in this section.
\begin{proof}[Proof of Theorem~\ref{thm orthogonal principal normals}]
If $m=1$, the normal bundle has rank one and the theorem follows immediately. Thus, it suffices to consider the case where $m\geq 2$.

Assume that on a regular set $\Omega$, there exist principal normals $\eta_i=\alpha\nu_i$ and $\eta_j=\beta\nu_j$ which are linearly independent and non-orthogonal. Then, by Lemma \ref{lem 3.4 non-orthogonal parallel}, after some necessary shrinking, we obtain that $\nabla\alpha=\nabla\beta=0$ on $\Omega$, which implies that $\alpha$ and $\beta$ are two nonzero constants.

Define $K=E_i\oplus\mathcal{N}$. We claim that $K$ is totally geodesic with respect to the connection $\nabla$. That is, for all $Y,Z\in \Gamma(K)$, $\nabla_Y Z\in \Gamma(K)$, which implies that the distribution $K$ is integrable. To prove the claim, we first select a normal vector field $\eta$ which is parallel with respect to $\nabla^\bot$ and
\begin{align*}
    \langle \eta,\nu_i \rangle=0,\qquad\langle \eta,\nu_k \rangle\neq0,
\end{align*}
for all $k\neq i$ and $\nu_k$ linearly independent with $\nu_i$. Indeed, for any $p\in \Omega$, set 
\begin{align*}
    H_k=\{\xi\in N_pM\mid \langle \xi,\nu_i \rangle=0,\ \langle \xi,\nu_k \rangle= 0\},
\end{align*}
where $H_k$ is a hyperplane of $\nu_i^\bot$. Since finitely many hyperplanes cannot cover $\nu_i^\bot$, we can select $\eta(p)\notin H_k$. By Lemma~\ref{lem parallel unitized principal normals}, the unitized principal normals are parallel. We then obtain such an $\eta$ by parallel transport.

Then, by the definition of $K$, we have
\begin{align*}
    K=\ker A_{\eta}.
\end{align*}
Since $A_{\eta}$ is self-adjoint and $\eta$ is parallel, the operator $A_{\eta}$ becomes a symmetric Codazzi tensor on $\Omega$ such that for every $Y,Z\in \Gamma(T\Omega)$,
\begin{align*}
    (\nabla_YA_{\eta})Z=(\nabla_ZA_{\eta})Y.
\end{align*}
In particular, for any $Y,Z\in \Gamma(K)$ and $W\in \Gamma(T\Omega)$,
\begin{align*}
    -A_{\eta}(\nabla_YZ)=(\nabla_YA_{\eta})Z,
\end{align*}
and 
\begin{align*}
    \langle -A_\eta(\nabla_YZ),W\rangle
    &=\langle(\nabla_Y A_\eta)Z,W\rangle
      =\langle(\nabla_Y A_\eta)W,Z\rangle\\
    &=\langle(\nabla_W A_\eta)Y,Z\rangle\\
    &=\langle\nabla_W(A_\eta Y)-A_\eta\nabla_WY,Z\rangle=0,
\end{align*}
so that $\nabla_YZ\in \ker A_\eta=K$, and the distribution is totally geodesic, the claim is proved.

Let $L$ be a connected leaf of $K$. Define $\mathcal{W}=K\oplus\mathbb{R}\nu_i$.
Since $B(Y,Z)\in\mathbb{R}\nu_i$ for any $Y,Z\in\Gamma(K)$, we obtain
\begin{align*}
    D_YZ=\nabla_YZ+B(Y,Z)\in \Gamma(\mathcal{W}).
\end{align*}
Since $D_{Y}\nu_i=-A_{\nu_i}Y\in \Gamma(K)\subset \Gamma(\mathcal{W})$, it follows that $\mathcal{W}$ is a subbundle of $T\mathbb{R}^{n+m}$ of rank $\dim L+1$ which is parallel along $L$. Hence, there exists an affine space $W\subset \mathbb{R}^{n+m}$ such that $L\subset W$ is a two-sided hypersurface with $\nu_i$ as a unit normal vector field.

Remark that if $\zeta=\gamma\nu_i\neq \eta_i$ is another nonzero principal normal in $\mathbb{R}\nu_i$. Since $\eta_i$ and $\eta_j$
are linearly independent and non-orthogonal, the same property holds for
$\zeta$ and $\eta_j$. Thus, applying Lemma \ref{lem 3.4 non-orthogonal parallel} again gives that $\gamma$ is also constant on $\Omega$. Since the shape operator of the hypersurface $L\subset W$ with respect to
$\nu_i$ is the restriction of $A_{\nu_i}$ to
$TL=E_i\oplus\mathcal N$, we obtain that all principal curvatures of $L$ are
constant. Moreover, since $-\eta_i$ is also a principal normal,
both $\alpha$ and $-\alpha$ occur as nonzero principal curvatures of $L$.

Finally, let $\kappa_1,\ldots,\kappa_g$ be distinct principal curvatures
of $L$, where $\kappa_s$ is the smallest positive one. Let the respective multiplicities be $m_1,\ldots,m_g$. Then, Cartan's identity \cite{Cartan1938} gives
\begin{align*}
    \sum_{t\ne s}m_t
    \frac{\kappa_s\kappa_t}{\kappa_s-\kappa_t}=0.
\end{align*}
However, since $\alpha$ and $-\alpha$ are nonzero, the sum above is strictly
negative, which is a contradiction. The theorem is thus proved.
\end{proof}

\section{A decomposition theorem for entire austere graphs with flat normal connection}\label{sec decomposition theorem for austere entire graph with flat normal connection}

In this section, we prove a theorem for an entire graph $M$ in a Euclidean space $L$, which states that if $M$ and $L$ admit an extrinsic decomposition, then each hypersurface factor $M_i\subset \Sigma_i$ is an entire graph.

As an application, we show that if a non-flat entire
austere graph with flat normal connection exists, then
it admits non-flat entire austere hypersurface graphs
as factors.

\begin{thm}\label{thm entire graph factors}
    Let $M^n$ be an entire graph in a Euclidean space
    $L^{n+r}$. Suppose that $L$ admits
    an orthogonal decomposition into Euclidean subspaces
    \begin{align*}
        L=\Sigma_1\oplus\cdots\oplus\Sigma_r\oplus\Sigma_0
    \end{align*}
   such that $M$ is the extrinsic product
    \begin{align*}
        M=M_1\times\cdots\times M_r\times\Sigma_0,
    \end{align*}
    where each $M_i\subset\Sigma_i$, $1\leq i\leq r$,
    is a smooth embedded hypersurface and $\Sigma_0$
    is a possibly trivial Euclidean factor.
    Then each $M_i$ is an entire graph in $\Sigma_i$.
\end{thm}

Let $H$ and $V$ be the horizontal and vertical spaces of the entire graph $M$,
respectively. Denote by $P_H$ and $P_i$ the
orthogonal projections of $L$ onto $H$ and $\Sigma_i$, respectively. Translating $M$ by $-a$ for some $a\in M$ translates
each $M_i$ by $-P_i a$ and preserves the entire graph
property. Thus, we may assume that $0\in M$ and hence
$0\in M_i$ for every $1\leq i\leq r$. 

We then identify $M_i$ with $M\cap\Sigma_i$, which is
closed in $\Sigma_i$ since $M$ is closed in $L$.
Moreover, $P_i|_M$ is a retraction onto $M_i$.
Since $M$ is diffeomorphic to $H$, each $M_i$ is
contractible and hence connected and two-sided.

Now we shall first prove the following lemma.

\begin{lem}\label{lem transverse}
    Under the assumptions of Theorem~\ref{thm entire graph factors},
    let $n_i$ be a unit normal field of $M_i\subset\Sigma_i$,
    $1\leq i\leq r$. Then, for any $x,x_0\in M_i$, there exists
    $\widetilde{x}\in M_i$ such that
    \begin{align*}
        \langle n_i(\widetilde{x}),x-x_0\rangle=0.
    \end{align*}
\end{lem}

\begin{proof}
    Let $\Phi\colon H\rightarrow M$ be the graph parametrization of $M$
    with horizontal space $H$ and vertical space $V$.
    Set $h=x-x_0$ and consider the curve
    \begin{align*}
        \gamma(t)=\Phi\bigl(P_H(x_0+th)\bigr),
        \qquad t\in[0,1].
    \end{align*}
    Since $\Phi=(P_H|_M)^{-1}$, we have
    \begin{align*}
        \gamma(0)=x_0,\qquad \gamma(1)=x,\qquad
        P_H\gamma(t)=P_H(x_0+th).
    \end{align*}
    Differentiating the last equality gives
    \begin{align}\label{eq lem transverse}
        h-\dot{\gamma}(t)\in V.
    \end{align}

    Since the function
    \begin{align*}
        t\longmapsto
        \langle x_0+th-\gamma(t),n_i(x_0)\rangle
    \end{align*}
    vanishes at both endpoints of $[0,1]$, Rolle's theorem
    gives some $t_0\in(0,1)$ such that
    \begin{align*}
        \langle h-\dot{\gamma}(t_0),n_i(x_0)\rangle=0.
    \end{align*}
    Thus, the $i$th component of $h-\dot{\gamma}(t_0)$
    belongs to $T_{x_0}M_i$, while all its other components
    coincide with those of $-\dot{\gamma}(t_0)$ since
    $h\in\Sigma_i$.

    By the product structure of $M$, it follows that
    $h-\dot{\gamma}(t_0)$ is tangent to $M$ at the point
    obtained from $\gamma(t_0)$ by replacing its $i$th
    component with $x_0$.
    Since $P_H|_M$ is a diffeomorphism, no nonzero vertical
    vector is tangent to $M$. Hence, by
    \eqref{eq lem transverse},
    \begin{align*}
        x-x_0=h=\dot{\gamma}(t_0)
        \in T_{P_i\gamma(t_0)}M_i.
    \end{align*}
    Taking $\widetilde{x}=P_i\gamma(t_0)$ completes the proof.
\end{proof}

\begin{proof}[Proof of Theorem~\ref{thm entire graph factors}]
For any $1\leq i\leq r$, and a nonzero vector $w\in \Sigma_i$, define the subspaces of $\Sigma_i$ and a map $\varphi_i$ as
\begin{align*}
    V_i=\mathbb{R}w,\qquad H_i=\Sigma_i\cap V_i^\perp,\qquad
    \varphi_i=P_{H_i}|_{M_i}\colon M_i\longrightarrow H_i.
\end{align*}
Then, we prove that there exists a direction $w\in \Sigma_i$ such that the map $\varphi_i$ becomes a diffeomorphism.

Let $n_i$ be a unit normal of $M_i$ in $\Sigma_i$. Since the projection is a linear map, the tangential satiesfies $(d\varphi_i)_x=P_{H_i}|_{T_xM_i}$, thus,
\begin{align*}
    \ker(d\varphi_i)_x=T_xM_i\cap\mathbb{R}w.
\end{align*}
While $\dim M_i=\dim \Sigma_i-1=\dim H_i$, $\varphi_i$ is a local diffeomorphism
if and only if $\langle n_i(x),w\rangle\neq 0$ for all $x\in M_i$.
Therefore, it suffices to consider the following subset
\begin{align*}
    C_i=\{v\in\Sigma_i\mid \langle n_i(x),v\rangle>0
    \text{ for all }x\in M_i\}.
\end{align*}

Denote $\Phi=(P_H|_M)^{-1}$, we claim that
\begin{equation}\label{eq thm 4.1 claim}
    z-P_i\Phi(P_Hz)\in C_i\cup(-C_i)\cup\{0\}
    \qquad\text{for all }z\in\Sigma_i.
\end{equation}
Indeed, set $p=\Phi(P_Hz)$, since $P_Hp=P_Hz$ and $P_H(z-p)=0$, it follows that $z-p\in V$. Then, for any $1\leq j\neq i\leq r$, applying
Lemma \ref{lem transverse} to $0,P_jp\in M_j$ gives 
$x_j\in M_j$ such that
\begin{equation}\label{eq thm 4.1 claim1}
    P_j(z-p)=0-P_jp\in T_{x_j}M_j.
\end{equation}
If there exists $x_i\in M_i$ such that
\begin{equation}\label{eq thm 4.1 claim2}
    P_i(z-p)=z-P_ip\in T_{x_i}M_i,
\end{equation}
then \eqref{eq thm 4.1 claim1} and \eqref{eq thm 4.1 claim2}
give $z-p\in T_qM$ at $q=(x_1,\ldots,x_r,0)$. It follows that $z-p\in T_qM\cap V=\{0\}$, since $P_H|_M$ is a diffeomorphism. Thus, $z=p$. It follows that if $z-P_ip\neq 0$, then $z\neq p$ and the product
\begin{align*}
    \langle n_i(x),z-P_i\Phi(P_Hz) \rangle\neq 0,
\end{align*}
for all $x\in M_i$, so that $z-P_i\Phi(P_Hz)\in C_i\cup (-C_i)$, the claim \eqref{eq thm 4.1 claim} is proved. Moreover, since $P_ip\in M_i$, taking $z\in\Sigma_i\setminus M_i$
shows that $C_i\neq\varnothing$.

Then, we prove that for every $w\in C_i$, $\varphi_i$ is injective.
Indeed, if $\varphi_i(x)=\varphi_i(x_0)$, then $x-x_0=tw$.
By Lemma~\ref{lem transverse}, this vector is tangent to $M_i$
at some point, which forces $t=0$. The injectivity is proved.

Finally, it suffices to select a $w\in C_i$ such that
$\varphi_i$ is surjective. Let $\{v_1,\cdots,v_d\}\subset C_i$
be a basis of $\operatorname{span}C_i$ and set
\begin{align*}
    w=v_1+\cdots+v_d\in C_i.
\end{align*}

For any $y\in H_i$, we claim that
\begin{equation}\label{eq thm 4.1 preimage}
    y+t_0w=P_i\Phi\bigl(P_H(y+t_0w)\bigr)
\end{equation}
for some $t_0\in\mathbb{R}$. Then, since $P_i(M)=M_i$,
it follows that $y+t_0w\in M_i$. Moreover, 
\begin{align*}
    \varphi_i(y+t_0w)
    =P_{H_i}(y+t_0w)=y,
\end{align*}
and the surjectivity of $\varphi_i$ is obtained. In fact, for any $t\in\mathbb{R}$, we have
\begin{align*}
    P_i\Phi\bigl(P_H(y+tw)\bigr)\in M_i,
\end{align*}
then, define the function as 
\begin{equation}\label{eq thm 4.1 scalar}
    f(t)=\bigl\langle n_i\bigl(P_i\Phi(P_Hy)\bigr),
    y+tw-P_i\Phi\bigl(P_H(y+tw)\bigr)\bigr\rangle.
\end{equation}
By \eqref{eq thm 4.1 claim},
\begin{align*}
    y+tw-P_i\Phi\bigl(P_H(y+tw)\bigr)
    \in C_i\cup(-C_i)\cup\{0\}.
\end{align*}
Thus $f(t)=0$ if and only if
\begin{align*}
    y+tw=P_i\Phi\bigl(P_H(y+tw)\bigr).
\end{align*}
Using \eqref{eq thm 4.1 claim} again, we have $y-P_i\Phi(P_Hy)\in \operatorname{span}C_i$, so that
\begin{align}\label{eq thm 4.1 coefficience}
    y-P_i\Phi(P_Hy)=\sum_{j=1}^d a_jv_j.
\end{align}
For each $t$, Lemma~\ref{lem transverse} gives
$\widetilde{x}\in M_i$ such that
\begin{align*}
    \bigl\langle n_i(\widetilde{x}),
    P_i\Phi\bigl(P_H(y+tw)\bigr)-P_i\Phi(P_Hy)
    \bigr\rangle=0.
\end{align*}
Hence, combining the above equation with \eqref{eq thm 4.1 coefficience} and the definition of $w$ gives that
\begin{align}\label{eq thm 4.1 sign}
        \bigl\langle n_i(\widetilde{x}),
        y+tw-P_i\Phi\bigl(P_H(y+tw)\bigr)\bigr\rangle&=\bigl\langle n_i(\widetilde{x}),
        y+tw-P_i\Phi(P_Hy)\bigr\rangle\notag\\
        &=\sum_{j=1}^d(a_j+t)
        \langle n_i(\widetilde{x}),v_j\rangle.
    \end{align}
While $v_j\in C_i$ for all $1\leq j\leq d$, we have $\langle n_i(\widetilde{x}),v_j \rangle>0$. Let $T>\max_j|a_j|$, then by \eqref{eq thm 4.1 sign}, 
\begin{align*}
     \bigl\langle n_i(\widetilde{x}),
        y-Tw-P_i\Phi\bigl(P_H(y-Tw)\bigr)\bigr\rangle<0,\quad \bigl\langle n_i(\widetilde{x}),
        y+Tw-P_i\Phi\bigl(P_H(y+Tw)\bigr)\bigr\rangle>0.
\end{align*}
Since $M_i$ is connected, it follows that $f(-T)<0<f(T)$, and the intermediate value theorem
yields a $t_0\in(-T,T)$ with $f(t_0)=0$. Thus
\begin{align*}
    P_i\Phi\bigl(P_H(y+t_0w)\bigr)=y+t_0w\in M_i,
\end{align*}
the claim is proved, and the surjectivity is obtained. The theorem is completed.
\end{proof}

As an application, we study an entire austere graph $M^n$ in Euclidean space $\mathbb{R}^{n+m}$ with flat normal connection.

\begin{thm}\label{thm deocomposition theorem}
    Let $M^n$ be an entire austere graph in
    $\mathbb{R}^{n+m}$ with flat normal connection.
    Suppose that $\dim N_1(p)=r\geq1$ for all
    $p$ in a regular domain $\Omega\subset U$.

    Then, after a translation, $M$ is an entire austere
    graph with flat normal connection in a Euclidean
    subspace $L\cong\mathbb{R}^{n+r}$ and admits
    the orthogonal decomposition
    \begin{align*}
        L&=\Sigma_1\oplus\cdots\oplus\Sigma_r\oplus\Sigma_0,\\
        M&=M_1\times\cdots\times M_r\times\Sigma_0,
    \end{align*}
    where each $M_i\subset\Sigma_i$, $1\leq i\leq r$,
    is a complete, simply connected, non-flat austere
    hypersurface and $\Sigma_0$ is a possibly trivial
    Euclidean factor. Moreover, each $M_i$ is an entire
    graph in $\Sigma_i$.
\end{thm}

First, we prove a codimension reduction lemma which states that $M^n$ can be isometrically embedded in $L\cong\mathbb{R}^{n+r}$ while remaining an entire austere graph with flat normal connection.

\begin{lem}\label{lem reduction of codimention}
    Let $M^n\subset\mathbb{R}^{n+m}$ be an entire austere graph with flat normal connection. Suppose that $\dim N_1=r\geq1$ on a regular neighborhood $\Omega$. Then, after a translation, $M$ becomes an austere entire graph with flat normal connection in a Euclidean space $L\cong\mathbb{R}^{n+r}$.
\end{lem}

\begin{proof}
    By the orthogonality Theorem~\ref{thm orthogonal principal normals} and Lemma \ref{lem parallel unitized principal normals}, the unitized principal normals $\{\nu_1,\cdots,\nu_r\}$ are parallel with respect to the normal connection and span the first normal bundle $N_1$ on $\Omega$, since they are pairwise orthogonal. Thus $N_1$ becomes a parallel subbundle of $N\Omega$ with rank $r$. If $r<m$, it follows from
\cite[Corollary~2.2]{DajczerTojeiro} that $\Omega$ is contained in an
$(n+r)$-dimensional affine subspace $\mathcal A$. While for $r=m$, take $\mathcal A=\mathbb R^{n+m}$.

We claim that $M\subset \mathcal{A}$. Indeed, let $\Phi$ be the graph parametrization of $M$ given by
    \begin{align*}
        \Phi\colon\mathbb{R}^n\longrightarrow M,\qquad x\longmapsto (x,F(x)),
    \end{align*}
   which is real analytic by
\cite[Theorem~6.8.1]{MorreyBook} and so is $F\colon\mathbb{R}^n\longrightarrow\mathbb{R}^m$. Let $b\in\Omega\subset \mathcal{A}$ and define $L=\mathcal{A}-b$. Then $L$ is an $(n+r)$-dimensional Euclidean space through the origin, and we obtain an analytic map $\Psi$ defined by
   \begin{align*}
       \Psi\colon\mathbb{R}^n\longrightarrow L^\bot,\qquad x\longmapsto P_{L^\bot}\bigl(\Phi(x)-b\bigr),
   \end{align*}
   where $P_{L^\bot}$ is the orthogonal projection map onto $L^\bot$. Thus, for any $x\in \Phi^{-1}(\Omega)$, we have $\Phi(x)\in \Omega,\Phi(x)-b\in L$, so that $\Psi\equiv 0$ on the connected open subset $\Phi^{-1}(\Omega)$. Since $\Psi$ is real analytic, it follows that $\Psi\equiv 0$ on $\mathbb{R}^n$ and thus $M\subset\mathcal{A}$. 

   Then set $a=\Phi(0)\in M\subset \mathcal{A}$ and $\widetilde{M}=M-a$. It follows that $L=\mathcal{A}-a$ and $\widetilde{M}\subset L$. Since $L$ is totally geodesic in $\mathbb{R}^{n+m}$, the translated submanifold $\widetilde{M}\subset L$ is also austere and has a flat normal connection.

Thus, it suffices to prove that $\widetilde M$ is an entire
graph in $L$. Let $H=\mathbb R^n\times\{0\}$ and
$V=\{0\}\times\mathbb R^m$ be the original horizontal and vertical
spaces of $M$, respectively, and let
$\pi\colon H\oplus V\to H$ be the orthogonal projection.
Since $a=\Phi(0)\in V$, the translated submanifold $\widetilde{M}$ remains an entire graph in $\mathbb{R}^{n+m}$, so that the restriction
\begin{align*}
    \pi|_{\widetilde M}\colon \widetilde M\longrightarrow H
\end{align*}
is a diffeomorphism whose inverse is $(x,0)\mapsto\Phi(x)-a$.

Set
\begin{align*}
    \widetilde V=L\cap V,\qquad
    \widetilde H=L\cap\widetilde V^\bot.
\end{align*}
Since $\widetilde M\subset L$ and $\pi(\widetilde M)=H$,
the linear map $\pi|_L\colon L\to H$ is surjective with kernel
$\widetilde V$. Hence
\begin{align*}
    \dim\widetilde V=r,\qquad
    \dim\widetilde H=n,
\end{align*}
and $\pi|_{\widetilde H}\colon \widetilde H\to H$
is a linear isomorphism.

Consequently, the map
\begin{align*}
    \widetilde\Phi
    \mathrel{:=}\bigl(\pi|_{\widetilde M}\bigr)^{-1}
    \circ\bigl(\pi|_{\widetilde H}\bigr)
    \colon\widetilde H\longrightarrow\widetilde M
\end{align*}
is a diffeomorphism. Moreover, for any $h\in\widetilde H$,
we have
\begin{align*}
    \pi\bigl(\widetilde\Phi(h)\bigr)=\pi(h),
\end{align*}
which implies that $\pi(\widetilde{\Phi}(h)-h)=0$, and
\begin{align*}
    \widetilde\Phi(h)-h\in L\cap V=\widetilde V.
\end{align*}
Thus, defining $\widetilde F(h)=\widetilde\Phi(h)-h$,
we obtain a smooth map
$\widetilde F\colon \widetilde H\to\widetilde V$ such that
\begin{align*}
    \widetilde M
    =\{h+\widetilde F(h)\mid h\in\widetilde H\}.
\end{align*}
Therefore, $\widetilde M$ is an entire graph in
$L=\widetilde H\oplus\widetilde V$. The lemma is proved.
\end{proof}

In the following paragraphs, we still denote by $M$ the entire graph in the Euclidean space $L$. We now establish the intrinsic and extrinsic decompositions of $M\subset L$.

\begin{prop}\label{prop decomposition M and L}
    Let $M^n\subset L\cong\mathbb{R}^{n+r}$ be the entire austere graph with flat normal connection obtained in Lemma~\ref{lem reduction of codimention}. Then there is an orthogonal splitting
     \begin{align*}
        L&=\Sigma_1\oplus\cdots\oplus\Sigma_r\oplus\Sigma_0,\\
        M&=M_1\times\cdots\times M_r\times \Sigma_0,
    \end{align*}
    where the factors $M_i\subset\Sigma_i$ are connected, complete, properly embedded, two-sided, non-flat austere hypersurfaces.
\end{prop}
\begin{proof}
First, denote the shape operator on $\Omega$ by $A_i=A_{\nu_i}$. Then, by Theorem~\ref{thm orthogonal principal normals} and Lemma~\ref{lem parallel unitized principal normals}, we have
\begin{align*}
    d\nu_i=-A_i,\qquad \im A_i=E_i,\qquad TM|_{\Omega}=E_1\oplus E_2\oplus\cdots\oplus E_r\oplus\mathcal{N}.
\end{align*}
Each $A_i$ has constant rank and vanishes on $E_i^\bot$. By the constant rank theorem, the image $S_i=\nu_i(\Omega)$ becomes a submanifold of the unit sphere in $L$ after shrinking $\Omega$ if necessary. Then, consider the joint Gauss map defined by
\begin{align*}
    \Gamma\colon \Omega\longrightarrow S_1\times\cdots\times S_r,
    \qquad
    \Gamma(q)=(\nu_1(q),\ldots,\nu_r(q)).
\end{align*}
For every $X\in T_qM$, we have
\begin{align*}
    d\Gamma_q(X)=(-A_1X,\ldots,-A_rX).
\end{align*}
Since $\nu_1(q),\ldots,\nu_r(q)$ form a basis of the normal space
of $M$ in $L$, it follows that
\begin{align*}
    \ker d\Gamma_q
    &=\bigcap_{i=1}^r\ker A_i(q)=\mathcal N_q,
\end{align*}
and 
\begin{align*}
\operatorname{rank}d\Gamma_q
    =n-\dim\mathcal N_q
      =\dim(S_1\times\cdots\times S_r).
\end{align*}
Thus, $\Gamma$ is a submersion. In particular, there are open
subsets $O_i\subset S_i$ such that
\begin{align*}
    O_1\times\cdots\times O_r\subset\Gamma(\Omega).
\end{align*}

Set $\Sigma_i=\operatorname{span}_{\mathbb R}O_i$.
For $i\neq j$, let $u\in O_i$ and $v\in O_j$.
Since $O_1\times\cdots\times O_r\subset\Gamma(\Omega)$,
there exists $z\in \Omega$ such that $\nu_i(z)=u$ and $\nu_j(z)=v$.
Hence
\begin{align*}
    \langle u,v\rangle
    =\langle\nu_i(z),\nu_j(z)\rangle=0.
\end{align*}
It follows that $\Sigma_i\perp\Sigma_j$ for $i\neq j$.
Defining $\Sigma_0=(\Sigma_1\oplus\cdots\oplus\Sigma_r)^{\perp}$,
we obtain the following orthogonal decomposition of $L$ as
\begin{align*}
    L=\Sigma_1\oplus\cdots\oplus\Sigma_r\oplus\Sigma_0.
\end{align*}
We then shrink $\Omega$ again so that $\Omega$ is a connected open set and $\Omega\subset\Gamma^{-1}(O_1\times\cdots\times O_r)$. Thus, for any $q\in\Omega$ and $1\leq i\leq r$,
\begin{align*}
    \nu_i(q)\in O_i\subset\Sigma_i.
\end{align*}

Second, we prove the intrinsic decomposition of $M$. For $0\leq i\leq r$, let $P_i\colon L\rightarrow \Sigma_i$ and $Q(p)\colon L\rightarrow T_pM$ be the orthogonal projections onto $\Sigma_i$ and $T_pM$, respectively. Since for all $j\geq 1$,
\begin{align*}
    P_i\nu_j=\delta_{ij}\nu_j,\qquad P_0\nu_j=0,
\end{align*}
it follows that for any $p\in\Omega$ and $v\in L$,
\begin{align*}
    Q(p)v=v-\sum_{j=1}^r\langle v,\nu_j \rangle\nu_j,
\end{align*}
and
\begin{align*}
    Q(p)P_iv&=P_iv-\sum_{j=1}^r\langle P_iv,\nu_j \rangle\nu_j=P_iv-\sum_{j=1}^r\langle v,P_i\nu_j \rangle\nu_j\\
    &=P_iv-\langle v,\nu_i \rangle\nu_i=P_iQ(p)v.
\end{align*}
While for $i=0$, we have $P_0Q(p)=Q(p)P_0=P_0$. Hence, for all $p\in\Omega$ and $i\geq 0$, we have
\begin{align}\label{eq prop 4.3 QP=PQ}
    Q(p)P_i=P_iQ(p).
\end{align}
The map $P_iQ-QP_i$ is real analytic on $M$ since the projection $Q$ is real analytic. By \eqref{eq prop 4.3 QP=PQ}, the map vanishes on the connected manifold $M$. It follows that \eqref{eq prop 4.3 QP=PQ} holds for every $p\in M$ and $0\le i\le r$, which implies that the map $P_iQ(p)$ is the orthogonal projection of $L$ onto $\mathcal{D}_i(p)$, where
\begin{align*}
    \mathcal{D}_i(p)=T_pM\cap \Sigma_i=P_i(T_pM).
\end{align*}
Thus,
\begin{align*}
    \dim\mathcal D_i(p)
    =\operatorname{rank}\bigl(P_iQ(p)\bigr)
    =\operatorname{tr}\bigl(P_iQ(p)\bigr).
\end{align*}
Since the trace is a continuous integer-valued function of $p$, it is constant on the connected manifold $M$, and it follows that
$\mathcal D_i$ is a smooth subbundle of $TM$.

Moreover, since the $\Sigma_i$ are pairwise orthogonal, it follows that
\begin{align*}
    TM=\mathcal D_1\oplus\cdots\oplus\mathcal D_r\oplus\mathcal D_0.
\end{align*}

By definition, for any $p\in \Omega$ and $1\leq i\leq r$, we have
\begin{align}\label{eq prop 4.3 Di}
    \Sigma_i=\mathcal{D}_i(p)+\mathbb{R}\nu_i(p),\qquad \Sigma_0=\mathcal{D}_0(p).
\end{align}
It follows that
\begin{align}\label{eq prop 4.3 rank Di}
    \rank \mathcal{D}_i=\dim \Sigma_i-1,\qquad \rank\mathcal{D}_0=\dim \Sigma_0.
\end{align}

We then prove that the subbundle $\mathcal{D}_i$ is parallel with respect to the connection $\nabla$ on $M$. Indeed, for any $Z\in \Gamma(\mathcal{D}_i)$ and $X\in \Gamma(TM)$,
\begin{align*}
    \nabla_XZ=QD_XZ=QD_XP_iZ.
\end{align*}
Since $P_i$ is an orthogonal projection on the linear space $L$, $P_i$ commutes with the connection $D$. Thus,
\begin{align*}
    \nabla_XZ&=QD_XP_iZ=QP_iD_XZ\\&=P_iQD_XZ=P_i\nabla_XZ\in \Gamma(\mathcal{D}_i),
\end{align*}
which proves the parallelism. Since $M$ is simply connected and complete and the distributions $\mathcal{D}_i$ are parallel, the de Rham decomposition theorem \cite[Theorem~8.2]{DajczerTojeiro} gives an isometry
\begin{align*}
    \Theta\colon M_1\times\cdots\times M_r\times M_0\longrightarrow M
\end{align*}
with complete, simply connected factors $M_i$, and the intrinsic decomposition is obtained.

Finally, it suffices to prove the extrinsic decomposition. To apply the extrinsic decomposition theorem of Moore \cite[Theorem~8.4]{DajczerTojeiro}, we shall prove that the second fundamental form is adapted, i.e., for all $i\neq j$, $B(\mathcal{D}_i,\mathcal{D}_j)=0$. In fact, for any $X\in \Gamma(\mathcal{D}_i)$ and $Y\in \Gamma(\mathcal{D}_j)$,
     \begin{align*}
         B(X,Y)=D_XY-\nabla_XY.
     \end{align*}
     Since $D_XY\in \Sigma_j$ and $\mathcal{D}_j$
    is parallel, $\nabla_XY\in \mathcal{D}_j\subset \Sigma_j$ and $B(X,Y)\in \Sigma_j$. Similarly, $B(Y,X)\in \Sigma_i$. While $\Sigma_i\perp \Sigma_j$ for $i\neq j$, we conclude that $B(\mathcal{D}_i,\mathcal{D}_j)=0$, and the extrinsic decomposition follows. Note that each $M_i$ is properly embedded in
$\Sigma_i$ since $M_i$ is closed in $M$ and $M$ is an entire graph which is properly embedded in $L$.

By \eqref{eq prop 4.3 rank Di}, the image of each factor $M_i$ is a hypersurface for $i\geq 1$. For $M_0$, the image is
open by equality of the dimensions and closed by properness. Consequently, $P_0(M)=\Sigma_0$.

Finally, for any $i\geq 1$, the factor $M_i$ is austere and non-flat. Indeed, let $n_i$ be the unit normal of $M_i\subset \Sigma_i$. We can then extend it to a unit normal of $M\subset L$ as
    \begin{align*}
        \Tilde{n}_i=(0,\ldots,0,n_i,0,\ldots,0).
    \end{align*}
Then, for any $u=(u_1,\ldots,u_r,u_0)\in T_pM$, where $u_i\in T_{p_i}M_i$, we have
\begin{align*}
    D_u\Tilde{n}_i&=(0,\ldots,0,D_{u_i}n_i,0,\ldots,0)\\
        &=(0,\ldots,0,-A_{n_i}^{M_i}u_i,0,\ldots,0).
\end{align*}
Thus,
\begin{align*}
    A_{\Tilde{n}_i}^M=0\oplus\cdots\oplus0\oplus A_{n_i}^{M_i}\oplus 0\oplus \cdots\oplus 0.
\end{align*}
Since $M$ is austere, it follows that $M_i$ is also austere, and for any $p\in \Omega$,
\begin{align*}
    \rank A_{n_i}^{M_i}=\rank A_{i}>0,
\end{align*}
which shows that $M_i$ is non-flat. The proposition is proved.
\end{proof}

\begin{proof}[Proof of Theorem~\ref{thm deocomposition theorem}]
    By Lemma~\ref{lem reduction of codimention} and
    Proposition~\ref{prop decomposition M and L}, we obtain the
    desired decomposition. Theorem \ref{thm entire graph factors} then implies that each $M_i$ is an entire graph in $\Sigma_i$, and the theorem follows.
\end{proof}

\section{Proof of the main theorem}\label{sec proof of the main theorem}
\begin{proof}[Proof of Theorem~\ref{thm main theorem}]
Let $M$ be an entire austere graph in $\mathbb{R}^{n+m}$ with flat normal connection, and let $r_*$ be the maximal common rank. We assume that $M$ is non-flat. Thus, $r_*>0$. On a regular neighborhood $\Omega$ in the maximal common rank set, suppose there are $r$ pairwise linearly independent principal normals. By Theorem~\ref{thm orthogonal principal normals}, these principal normals are orthogonal, which implies that
\begin{align*}
    \dim N_1\equiv r\quad\text{on } \Omega.
\end{align*}
Then, since $M$ is an entire graph, Theorem~\ref{thm deocomposition theorem} implies that it can be properly embedded in $L\cong \mathbb{R}^{n+r}$ while remaining an austere entire graph with flat normal connection. Moreover, $M$ admits a decomposition such that
\begin{align*}
    M=M_1\times\cdots\times M_r\times \Sigma_0,
\end{align*}
where at least one factor $M_i$ is a non-flat entire austere hypersurface graph properly embedded in the Euclidean space $\Sigma_i$. 

However, the theorem of Ge--Jia--Zhou \cite[Theorem~1.1]{GeJiaZhou} states that the factor $M_i\subset \Sigma_i$ above is an affine hyperplane, which contradicts its non-flatness. Thus, the original graph $M$ is affine, and the proof of the main theorem is complete.
\end{proof}

The following example illustrates that the assumption of a flat normal connection is essential for the main theorem.

\begin{exmp}
Consider the graph $M$ of the holomorphic map $F(z)=z^2$. Then $M$ has the real parametrization 
\begin{align*}
    f\colon\mathbb{R}^2\longrightarrow\mathbb{R}^4,\qquad
    (x,y)\longmapsto(x,y,x^2-y^2,2xy).
\end{align*}
We then prove that $M$ has a non-flat normal connection. In fact, at the origin, the coordinate frame and the normal frame are 
\begin{equation*}
    \begin{aligned}
        f_x&=(1,0,0,0),\qquad & f_y&=(0,1,0,0),\\
        n_1&=(0,0,1,0),       & n_2&=(0,0,0,1).
    \end{aligned}
\end{equation*}
Since
\begin{align*}
    f_{xx}=(0,0,2,0),\qquad f_{xy}=(0,0,0,2),\qquad f_{yy}=(0,0,-2,0),
\end{align*}
the shape operators become
\begin{align*}
    A_1=\begin{pmatrix}
        2 & 0\\
        0 & -2
    \end{pmatrix},\qquad A_2=\begin{pmatrix}
        0 & 2\\
        2 & 0
    \end{pmatrix},
\end{align*}
so that $[A_1,A_2]\neq 0$. Thus, the normal connection is non-flat. Moreover, since the traces of the operators are zero, the surface is austere. Thus, this example illustrates that the assumption of a flat normal connection is essential.
\end{exmp}

As a corollary of the main theorem, we obtain Corollary~\ref{cor main theorem} by identifying $\C^k$ and $\C^\ell$ with $\R^{2k}$ and $\R^{2\ell}$, respectively. Note that these graphs do not have to be complex affine graphs. This can be seen in the following example.
\begin{exmp}
The graph of $F(z)=\overline z$ in $\C^2$ is totally geodesic and
has flat normal connection. However, $F$ is not holomorphic. Consequently, the map $F$ is not complex affine, and the conjugate-linear
term in \eqref{eq cor main theorem} is necessary.
\end{exmp}

\section*{AI Assistance Disclosure}
The authors used AI to discuss proof strategies and improve the writing. The authors wrote all mathematical content according to
their own understanding and take full responsibility for this manuscript.

% \printbibliography


\begin{thebibliography}{99}
\raggedright

\bibitem{Almgren}
F. J. Almgren, Jr.,
\emph{Some interior regularity theorems for minimal surfaces and an
extension of Bernstein's theorem},
Ann. of Math. (2) \textbf{84} (1966), 277--292.

\bibitem{Bernstein}
S. Bernstein,
\emph{Sur un th\'eor\`eme de g\'eom\'etrie et son application aux
\'equations aux d\'eriv\'ees partielles du type elliptique},
Comm. Soc. Math. Kharkov (2) \textbf{15} (1915), no.~1, 38--45.

\bibitem{BombieriDeGiorgiGiusti}
E. Bombieri, E. De Giorgi, and E. Giusti,
\emph{Minimal cones and the Bernstein problem},
Invent. Math. \textbf{7} (1969), 243--268.

\bibitem{Cartan1938}
\'E. Cartan,
\emph{Familles de surfaces isoparam\'etriques dans les espaces
\`a courbure constante},
Ann. Mat. Pura Appl. \textbf{17} (1938), 177--191.

\bibitem{ChengMejiaZhou}
X. Cheng, T. Mejia, and D. Zhou,
\emph{Stability and compactness for complete $f$-minimal surfaces},
Trans. Amer. Math. Soc. \textbf{367} (2015), no.~6, 4041--4059.

\bibitem{DajczerTojeiro}
M. Dajczer and R. Tojeiro,
\emph{Submanifold Theory: Beyond an Introduction},
Universitext, Springer, New York, 2019.

\bibitem{DeGiorgi}
E. De Giorgi,
\emph{Una estensione del teorema di Bernstein},
Ann. Scuola Norm. Sup. Pisa Cl. Sci. (3) \textbf{19} (1965), 79--85.

\bibitem{DingJostXin}
Q. Ding, J. Jost, and Y. L. Xin,
\emph{Minimal graphs of arbitrary codimension in Euclidean space with bounded $2$-dilation},
Math. Ann. \textbf{390} (2024), 3355--3418.

\bibitem{DuMooneyYangZhu}
W. Du, C. Mooney, Y. Yang, and J. Zhu,
\emph{A half-space Bernstein theorem for anisotropic minimal graphs},
J. Eur. Math. Soc. (2025), published online first,
\href{https://doi.org/10.4171/JEMS/1695}{doi:10.4171/JEMS/1695}.

\bibitem{Fleming}
W. H. Fleming,
\emph{On the oriented Plateau problem},
Rend. Circ. Mat. Palermo (2) \textbf{11} (1962), 69--90.

\bibitem{GeJiaZhou}
J. Q. Ge, K. Jia, and Y. Zhou,
\emph{A Bernstein theorem for entire austere graphs},
 \href{https://arxiv.org/abs/2612.32035}{arXiv:2612.32035}.

\bibitem{GeZhou}
J. Q. Ge and Y. Zhou,
\emph{Austere matrices, austere submanifolds and Dupin hypersurfaces},
Adv. Math. \textbf{482} (2025), Paper No.~110645, 27~pp.

\bibitem{HarveyLawson}
R. Harvey and H. B. Lawson, Jr.,
\emph{Calibrated geometries},
Acta Math. \textbf{148} (1982), 47--157.

\bibitem{IkawaSakaiTasaki}
O. Ikawa, T. Sakai, and H. Tasaki,
\emph{Weakly reflective submanifolds and austere submanifolds},
J. Math. Soc. Japan \textbf{61} (2009), no.~2, 437--481.

\bibitem{MorreyBook}
C. B. Morrey, Jr.,
\emph{Multiple Integrals in the Calculus of Variations},
Grundlehren der mathematischen Wissenschaften, vol.~130,
Springer-Verlag, Berlin--Heidelberg--New York, 1966.

% \bibitem{Ogden}
% W. J. Ogden,
% \emph{Calibrated submanifolds with flat normal bundles},
% Math. Z. \textbf{312} (2026), Paper No.~59.

\bibitem{Simons}
J. Simons,
\emph{Minimal varieties in Riemannian manifolds},
Ann. of Math. (2) \textbf{88} (1968), 62--105.

\bibitem{SWX}
K. Smoczyk, G. Wang, and Y. L. Xin,
\emph{Bernstein type theorems with flat normal bundle},
Calc. Var. Partial Differential Equations \textbf{26} (2006), 57--67.

\bibitem{TsaiTsuiWanWang}
C.-J. Tsai, M.-P. Tsui, J. Wan, and M.-T. Wang,
\emph{Constructing entire minimal graphs by evolving planes},
Calc. Var. Partial Differential Equations \textbf{65} (2026),
Paper No.~196, 20~pp.

\bibitem{Wang}
M.-T. Wang,
\emph{On graphic Bernstein type results in higher codimension},
Trans. Amer. Math. Soc. \textbf{355} (2003), no.~1, 265--271.

\end{thebibliography}
\end{document}